\documentclass[reqno,12pt]{amsart}
\usepackage[mathscr]{eucal}
\usepackage{amsmath}
\usepackage{amssymb}
\usepackage{latexsym}
\usepackage{amsthm}
\usepackage{color}
\usepackage[hidelinks]{hyperref}
\usepackage{bookmark}
\usepackage{cite}
\hypersetup{pdftitle={Sharp rigidity of alpha-relative parabolic hyperspheres}}

\newtheorem{thm}{\indent Theorem}[section]

\newtheorem{lem}[thm]{\indent Lemma}

\newtheorem{rmk}{{\indent\bf Remark}}[section]

\newcommand{\lmx}{\left(\begin{matrix}}
\newcommand{\rmx}{\end{matrix}\right)}
\newcommand{\bbr}{{\mathbb R}}
\newcommand{\be}{\begin{equation}}
\newcommand{\ee}{\end{equation}}

\newcommand{\abs}[1]{\left\lvert#1\right\rvert}

\numberwithin{equation}{section}
\allowdisplaybreaks[2]

\begin{document}

\title[Sharp rigidity of $\alpha$-relative parabolic hyperspheres]
{{Sharp rigidity of $\alpha$-relative parabolic hyperspheres}}

\author{Yalin Sun}
\address{School of Mathematics and Statistics,
Henan Normal University,\newline Xinxiang 453007,
People's Republic of China}
\email{ylsun2024@126.com}

\author{Jingfang Xiao}
\address{
School of Mathematics and Statistics,
Henan Normal University,\newline Xinxiang 453007,
People's Republic of China}
\email{jfxiao2026@126.com}

\author{Ruiwei Xu}
\address{
School of Mathematics and Statistics,
Henan Normal University,\newline Xinxiang 453007,
People's Republic of China}
\email{rwxu@htu.edu.cn}


\thanks{R. Xu is the corresponding author}

\date{}


\begin{abstract}
In this paper, we establish a sharp extension of the classical
J\"orgens--Calabi--Pogorelov theorem to $\alpha$-relative
parabolic affine hyperspheres in Li-geometry.
Let $f$ be a smooth strictly convex function on $\bbr^n$, $n\geq2$,
satisfying the Monge--Amp\`{e}re equation
$$
 \left(\det\left(\tfrac{\partial^2 f}{\partial x_i\partial x_j}\right)\right)^{\frac{\alpha}{n+2}}
 =a_{n+1}-\sum_{i=1}^n a_i\tfrac{\partial f}{\partial x_i},
$$
where $\alpha\ne0$ and $(a_1,\ldots,a_{n+1})^T$
is a constant vector. We prove that $f$ is a quadratic polynomial if
$\alpha\notin[\tfrac{n+2}{n},n+2]$, extending the
rigidity theorem of Xu and Zhu
[\emph{Manuscripta Math.}, 2017] to the additional
interval $[\tfrac{n+2}{n+1},\tfrac{n+2}{n})$.
For each $\alpha\in[\tfrac{n+2}{n},n+2]$ and each $(a_1,\ldots,a_n)^T\ne0$,
we construct a smooth strictly convex non-quadratic entire solution,
thereby establishing the sharpness of the rigidity range.
Moreover, if the assumption that $f$ is entire is replaced by
the Euclidean completeness of its graph over a convex domain,
we show that the rigidity range
$\alpha\notin[\tfrac{n+2}{n+1},n+2]$
obtained by Xu and Zhu is sharp.
\end{abstract}

\maketitle
\renewcommand{\baselinestretch}{1}
\renewcommand{\arraystretch}{1.2}

\section{Introduction}\label{sec:1}

Let $X\colon M\to\bbr^{n+1}$ be a locally strictly convex
hypersurface immersion, and let $X_t$, $t\in[0,T]$, be a smooth
family of such immersions with $X_0=X$. The \emph{affine normal
flow} is defined by
\be\label{eq:1.1}
 \tfrac{\partial X_t}{\partial t}=Y_t,
\ee
where $Y_t$ is the affine normal field. Up to tangential
reparametrization, its normal velocity is $K^{1/(n+2)}\nu$, where
$K$ is the Gauss--Kronecker curvature and $\nu$ is the inward
Euclidean unit normal. Chow's theorem implies that every smooth,
closed, strictly convex hypersurface shrinks to a point in finite
time \cite[Theorem~1.3]{C}; Andrews proved smooth convergence,
after rescaling about the extinction point to keep the enclosed volume fixed, to an ellipsoid \cite{A}.
Moreover, every ancient solution is either a shrinking ellipsoid
or a translating elliptic paraboloid \cite{LT}.

Let $\mathbf{a}:=(a_1,\ldots,a_{n+1})^T\in\bbr^{n+1}$
be a fixed nonzero vector, where the superscript $T$ denotes transpose.
The hypersurface $M$ is called a \emph{translating soliton}
of the affine normal flow with translating vector $\mathbf{a}$ if
\be\label{eq:1.2}
\mathbf{a}^{\perp}=Y_0,
\ee
where $\mathbf{a}^{\perp}$ denotes the affine normal component
of $\mathbf{a}$ along $X$.

Suppose now that $M$ is the graph of a smooth strictly convex
function $f=f(x)$ defined on a domain $\Omega\subset\bbr^n$,
where $x=(x_1,\ldots,x_n)^T$.
Throughout this paper, a function $f$ is said to be strictly
convex if its Hessian matrix $(f_{ij})$ is positive definite,
where $f_i:=\tfrac{\partial f}{\partial x_i}$ and
$f_{ij}:=\tfrac{\partial^2 f}{\partial x_i\partial x_j}$.  
If we consider this graph immersion equipped with equiaffine normalization, 
then equiaffine conormal vector of $M$ is given by
\be\label{eq:1.3}
 U:=\rho(-f_1,\ldots,-f_n,1)^T,\qquad
 \rho:=\bigl(\det(f_{ij})\bigr)^{-\frac1{n+2}}.
\ee
Since $\langle U,Y_0\rangle=1$,  \eqref{eq:1.2} is equivalent to $ \langle U,\mathbf{a}\rangle=1.$
It follows from \eqref{eq:1.3} that
$M$ is a translating soliton of the affine normal flow with
translating vector $\mathbf{a}$ if and only if $f$ satisfies
\be\label{eq:1.4}
 \bigl(\det(f_{ij})\bigr)^{\frac{1}{n+2}}
 =a_{n+1}-\sum_{i=1}^n a_i f_i.
\ee
By Proposition~9.1 of \cite{LT}, the graph of every smooth
strictly convex solution of \eqref{eq:1.4} is a parabolic
affine hypersphere with constant affine normal $\mathbf{a}$.

Consider the special case $\mathbf{a}=(0,\ldots,0,1)^T$
and $\Omega=\bbr^n$ in equiaffine geometry.
Equation \eqref{eq:1.4} then reduces to
\be\label{eq:1.5}
 \det(f_{ij})=1\qquad\text{on }\bbr^n.
\ee
The celebrated J\"{o}rgens--Calabi--Pogorelov theorem
\cite{Calabi,Jorgens,Pogorelov} states that every smooth strictly
convex entire solution of \eqref{eq:1.5} is a quadratic polynomial. Geometrically, this means that every entire parabolic affine
hypersphere is an elliptic paraboloid. For other proofs
and generalizations of this theorem, see
\cite{CaffarelliLi,CaffarelliLiPeriodic,ChengYau,Gutierrez,JostXin,LiXu,LXSJ}.
Equiaffine geometry can be viewed as a special case of
the $\alpha$-relative geometry introduced by An-Min Li,
also called \emph{Li-geometry}.
In this setting, each $\alpha\in\bbr$ determines a relative
normalization with its associated relative normal and metric.
In particular, $\alpha=1$ corresponds to the equiaffine
normalization. On the topic of Li geometry, see
\cite{WuZhao,XiongYang,Xu2008, XXS,XZ,NS}.

In this paper, we determine the sharp range of $\alpha$
for which the conclusion of the
J\"orgens--Calabi--Pogorelov theorem holds for entire
$\alpha$-relative parabolic affine hyperspheres.
As in \cite{Xu2008},  we consider another conormal vector field given by
\be\label{eq:1.6}
 U^{(\alpha)}:=\rho^\alpha(-f_1,\ldots,-f_n,1)^T,
\ee
which called \emph{$\alpha$-relative normalization} at first.  
Later, it named  \emph{Li-normalization} because  An-Min Li delivered a series of lectures on this relative geometry.
By \eqref{eq:2.7}, a constant vector $\mathbf{a}$ is the
$\alpha$-relative normal of the graph if and only if
$\langle U^{(\alpha)},\mathbf{a}\rangle=1$.
For $\alpha\ne0$, it follows from \eqref{eq:1.3} and
\eqref{eq:1.6} that  $M$ is a translating soliton of $\alpha$-normal flow with translating vector $\mathbf{a}$
if and only if  $f$ satisfies  
\be\label{eq:1.7}
 \bigl(\det(f_{ij})\bigr)^{\frac{\alpha}{n+2}}
 =a_{n+1}-\sum_{i=1}^n a_i f_i.
\ee
See also Proposition~2.2 of \cite{XZ}.
Since $(f_{ij})$ is positive definite, the right-hand side of
\eqref{eq:1.7} is automatically positive. Thus \eqref{eq:1.7}
is equivalent to
$\det(f_{ij})=(a_{n+1}-\sum_{i=1}^n a_i f_i)^{\frac{n+2}{\alpha}}$, which used in the
subsequent calculations. For $\alpha=1$, \eqref{eq:1.7}
reduces to \eqref{eq:1.4}.

We now consider smooth strictly convex entire solutions of
\eqref{eq:1.7}.
If $(a_1,\ldots,a_n)^T=0$, the right-hand side of
\eqref{eq:1.7} is a positive constant, and hence the
J\"orgens--Calabi--Pogorelov theorem implies that
$f$ is a quadratic polynomial.
We therefore focus on the case $(a_1,\ldots,a_n)^T\ne0$.
Xu \cite{Xu2008} studied the Bernstein properties of
$\alpha$-relative parabolic affine hyperspheres and proved that
every smooth strictly convex
entire solution of \eqref{eq:1.7} is a quadratic
polynomial whenever
$\alpha\notin
 (n+2)\left[\tfrac{3-\sqrt{2n-1}}{4},\tfrac{3+\sqrt{2n-1}}{4}\right]$.
Xu and Zhu \cite{XZ} subsequently extended the rigidity range
by estimating the Hessian determinant on sections and using
barrier functions to derive gradient estimates.
They obtained the following theorem.

\begin{thm}[\cite{XZ}]\label{thm:1.1}
Let $f$ be a smooth strictly convex function defined on $\bbr^n$
satisfying \eqref{eq:1.7}.  If $\alpha\notin[\tfrac{n+2}{n+1},\,n+2]$, then the function $f$
must be a quadratic polynomial.
\end{thm}

Moreover, Xu and Zhu \cite{XZ} constructed a non-quadratic
entire solution of \eqref{eq:1.7} for $\alpha=n+2$ and
posed the following problem:

\textbf{Problem.}
Let $f$ be a smooth strictly convex function defined on $\bbr^n$
satisfying the Monge--Amp\`ere equation \eqref{eq:1.7}.
If $\alpha\ne n+2$, is $f$ a quadratic polynomial?

In this paper, we give a negative answer to this problem
and determine the sharp rigidity range for all $n\ge2$.
We first extend Theorem~\ref{thm:1.1} to the range
$\tfrac{n+2}{n+1}\le\alpha<\tfrac{n+2}{n}$.
The main difficulty is to obtain a global upper bound for
$\rho^{-\alpha}$. The corresponding estimate in Lemma~3.1 (ii)
of Xu and Zhu \cite{XZ} relies on the positivity of $p-n-1$,
where $p:=\tfrac{n+2}{\alpha}$, and hence does not directly
apply when $n<p\le n+1$.
To overcome this difficulty, we exploit the assumption
that $f$ is entire, which allows arbitrary translations
along the $x_1$-axis in normalized coordinates.
These translations give rise to a parabolic Monge--Amp\`ere
equation \eqref{eq:3.4}. By comparing a solution of this equation with
its rescalings via the weak maximum principle for linear
parabolic equations, we obtain the desired bound under
the weaker condition $p>n$.

We then show that $\rho$ is constant by deriving a gradient
estimate on sections.
For this purpose, we consider the $\alpha$-relative
metric studied by Xu \cite{Xu2008} and the associated quantity
\be\label{eq:1.8}
 G^{(\alpha)}:=\rho^\alpha\sum_{i,j=1}^n f_{ij}\,dx_i\,dx_j,
 \qquad
 \Phi^{(\alpha)}:=\tfrac{|\nabla^{(\alpha)}\rho|_\alpha^2}{\rho^2},
\ee
where the gradient and norm are taken with respect to the $\alpha$-relative
metric $G^{(\alpha)}$.
In Lemma~\ref{lem:2.2}, we reformulate the differential inequality
in Proposition~3.1 of Xu \cite{Xu2008} in terms
of $G^{(\alpha)}$ and $\Phi^{(\alpha)}$. This enables us to estimate $\Phi^{(\alpha)}$ on sections.
Combining this estimate with the global upper bound for $\rho^{-\alpha}$, we
conclude that if $\alpha\notin\left[\tfrac{n+2}{n},\,n+2\right]$, then
\eqref{eq:1.7} admits no smooth strictly convex entire solution unless
$a_1=\cdots=a_n=0$. This gives the following rigidity theorem:
\begin{thm}\label{thm:1.2}
Let $n\ge2$ and $\alpha\ne0$.
Let $f$ be a smooth strictly convex function defined on $\bbr^n$
satisfying \eqref{eq:1.7}.
If
\be\label{eq:1.9}
 \alpha\notin\left[\tfrac{n+2}{n},\,n+2\right],
\ee
then $f$ is a quadratic polynomial.
\end{thm}

Our second result establishes the sharpness of the rigidity range
in Theorem~\ref{thm:1.2}.
For each $\alpha\in[\tfrac{n+2}{n},n+2]$, we construct a non-quadratic entire solution of \eqref{eq:1.7} with $\mathbf{a}=(-1,0,\ldots,0,1)^T$.
Set $p:=\tfrac{n+2}{\alpha}\in[1,n]$ and choose
$k\in\{1,\ldots,n-1\}$ such that $k\le p\le k+1$.
For $x\in\bbr^n$, we define
\be\label{eq:1.10}
 f_\alpha(x):=\int_0^\sigma H_p^{-1}(s)\,ds
 +\tfrac{k+1-p}{2}x_{k+1}^2+\tfrac12\sum_{i=k+2}^n x_i^2-x_1+1,
\ee
where
\be\label{eq:1.11}
 \begin{aligned}
 \sigma&:=x_1+\tfrac12\sum_{i=2}^k x_i^2+\tfrac{p-k}{2}x_{k+1}^2,\\
 H_p(r)&:=\int_1^r t^{k-1-p}\bigl[(k+1-p)+(p-k)t\bigr]\,dt,
 \qquad r>0,
 \end{aligned}
\ee
and $H_p^{-1}$ denotes the inverse of the increasing diffeomorphism
$H_p\colon(0,+\infty)\to\bbr$.
Empty sums here are understood to be zero.
Using the normalization in Lemma~\ref{lem:2.1}, we obtain the following
existence theorem.

\begin{thm}\label{thm:1.3}
Let $n\ge2$ and $\alpha\in[\tfrac{n+2}{n},n+2]$.
For every constant vector $\mathbf{a}=(a_1,\ldots,a_{n+1})^T$
with $(a_1,\ldots,a_n)^T\ne0$,  the equation
\eqref{eq:1.7} admits a smooth strictly convex
non-quadratic entire solution.
\end{thm}

Together, Theorems~\ref{thm:1.2} and~\ref{thm:1.3}
determine the sharp rigidity range for entire $\alpha$-relative
parabolic affine hyperspheres in every dimension $n\ge2$.

\begin{rmk}\label{rmk:1.1}
At the discrete parameter values $p=1,\ldots,n$,
we have $H_p(r)=\ln r$, and \eqref{eq:1.10} reduces to
\be\label{eq:1.12}
 f_\alpha(x)=
 \exp\left(x_1+\tfrac12\sum_{i=2}^p x_i^2\right)
 -x_1+\tfrac12\sum_{i=p+1}^n x_i^2,
 \qquad x\in\bbr^n.
\ee
In particular, when $p=1$, this coincides with the example
of Xu and Zhu \cite[p.~505]{XZ} for $\alpha=n+2$.
\end{rmk}

The assumption that $f$ is entire is essential for the
improvement in
Theorem~\ref{thm:1.2}.
Indeed, the construction in \eqref{eq:1.10} and
\eqref{eq:1.11} can be extended to
$\alpha\in[\tfrac{n+2}{n+1},\tfrac{n+2}{n})$,
precisely the range in which Theorem~\ref{thm:1.2}
improves upon Theorem~\ref{thm:1.1}.
For $p=\tfrac{n+2}{\alpha}\in(n,n+1]$, set
\be\label{eq:1.13}
 \sigma(x):=x_1+\tfrac12\sum_{i=2}^n x_i^2,\qquad
 \Omega:=\{x\in\bbr^n:\sigma(x)<\tfrac1{p-n}\}.
 \ee
For $x\in\Omega$, define
\be\label{eq:1.14}
 f_\alpha(x):=-x_1+1+
 \begin{cases}
 \tfrac{\bigl(1-(p-n)\sigma(x)\bigr)^{-\frac{n+1-p}{p-n}}-1}{n+1-p},
 & n<p<n+1,\\[6pt]
 -\ln\bigl(1-\sigma(x)\bigr), & p=n+1.
 \end{cases}
\ee
Then, for $\mathbf{a}=(-1,0,\ldots,0,1)^T$,
$f_\alpha$ is a smooth strictly convex non-quadratic
solution of \eqref{eq:1.7} which is not entire but
has a Euclidean complete graph. We show a weaker version of  Theorem~\ref{thm:1.1},
which shows that the rigidity range of Xu and Zhu is sharp in the class of
Euclidean complete graph.

\begin{thm}\label{thm:1.4}
Let $n\ge2$ and $\alpha\ne0$. Let $f$ be a smooth strictly convex
solution of \eqref{eq:1.7} on a convex domain $\Omega\subset\bbr^n$
whose graph is Euclidean complete.
\begin{itemize}
\item[(i)] If $\alpha\notin[\tfrac{n+2}{n+1},n+2]$, then
$\Omega=\bbr^n$ and $f$ is a quadratic polynomial.
\item[(ii)] For every $\alpha\in[\tfrac{n+2}{n+1},n+2]$ and every
constant vector $\mathbf{a}=(a_1,\ldots,a_{n+1})^T$ with
$(a_1,\ldots,a_n)^T\ne0$, there exists a smooth strictly convex
non-quadratic solution of \eqref{eq:1.7} on a convex domain whose
 graph is Euclidean complete. Moreover, for
$\alpha\in[\tfrac{n+2}{n+1},\tfrac{n+2}{n})$, the domain can be
chosen to be a proper subset of  $\bbr^n$.
\end{itemize}
\end{thm}

This paper is organized as follows.
In Section~\ref{sec:2}, we normalize the Monge--Amp\`ere
equation \eqref{eq:1.7} and reformulate Xu's differential
inequality \cite{Xu2008} in terms of the $\alpha$-relative
metric.  In Section~\ref{sec:3}, we first establish a global upper bound for the
Hessian determinant $\rho^{-\alpha}$ on $\bbr^n$ (Lemma~\ref{lem:3.2}); combining this
bound with a section estimate for $\Phi^{(\alpha)}$ then yields
Theorem~\ref{thm:1.2}. In Section~\ref{sec:4}, we give the proofs of
Theorem~\ref{thm:1.3} and Theorem~\ref{thm:1.4}.

\section{Preliminaries}\label{sec:2}

Let $f$ be a smooth strictly convex function on a convex domain
$\Omega\subset\bbr^n$, $n\ge2$.
Consider the graph hypersurface
$$
 M:=\{(x_1,\ldots,x_n,f(x))^T:x\in\Omega\},
$$
where $x=(x_1,\ldots,x_n)^T$.
For a smooth function $\varphi$ on $\Omega$, we write
$$
 \varphi_i:=\tfrac{\partial\varphi}{\partial x_i},\qquad
 \varphi_{ij}:=\tfrac{\partial^2\varphi}{\partial x_i\partial x_j},
 \qquad
 D\varphi:=(\varphi_1,\ldots,\varphi_n)^T,
$$
where $D\varphi$ denotes the Euclidean gradient of $\varphi$.
Unless otherwise indicated, we use the Einstein summation
convention, with repeated indices summed from $1$ to $n$.

We first normalize equation \eqref{eq:1.7} in the case
$(a_1,\ldots,a_n)^T\ne0$.

\begin{lem}\label{lem:2.1}
Suppose $n\ge2$, $\alpha\ne0$, and
$(a_1,\ldots,a_n)^T\ne0$. The graph of a smooth strictly convex solution of
\eqref{eq:1.7} is Calabi affinely equivalent to the graph
of a solution of
\be\label{eq:2.1}
 \det(f_{ij})=(f_1)^p,\qquad (f_{ij})>0,\qquad
 f_1>0,\qquad p:=\tfrac{n+2}{\alpha}.
\ee
\end{lem}

\textbf{Proof.}
After permuting the first $n$ coordinates, we may assume that $a_1\ne0$.
First, consider the linear transformation of coordinates
$\tilde{x}=Ax$, where $A=(A_{ij})$ is determined by
\be\label{eq:2.2}
\begin{aligned}
 \tilde{x}_1&=-\tfrac{|a_1|}{a_1}x_1,\qquad
 \tilde{x}_2=|a_1|^{\tfrac{p}{2}}\left(x_2-\tfrac{a_2}{a_1}x_1\right),\\
 \tilde{x}_j&=x_j-\tfrac{a_j}{a_1}x_1,\qquad 3\le j\le n.
\end{aligned}
\ee
It follows from \eqref{eq:2.2} that
$$
 A(a_1,\ldots,a_n)^T=(-|a_1|,0,\ldots,0)^T,
 \qquad
 (\det A)^2=|a_1|^p.
$$
Set $\tilde{f}(\tilde{x}):=f(A^{-1}\tilde{x})$ for
$\tilde{x}\in A\Omega$.
The chain rule gives
$$
 f_i(x)=\sum_{j=1}^n A_{ji}\tilde{f}_j(\tilde{x}),\qquad
 f_{ij}(x)=\sum_{k,\ell=1}^n A_{ki}A_{\ell j}
           \tilde{f}_{k\ell}(\tilde{x}).
$$
Equation \eqref{eq:1.7} then reduces to
\be\label{eq:2.3}
 \det(\tilde{f}_{ij})
 =\left(\tfrac{a_{n+1}}{|a_1|}+\tilde{f}_1\right)^p,
 \qquad
 \tfrac{a_{n+1}}{|a_1|}+\tilde{f}_1>0.
\ee
Next, define
\be\label{eq:2.4}
 \bar{f}(\tilde{x})
 :=\tilde{f}(\tilde{x})+\tfrac{a_{n+1}}{|a_1|}\tilde{x}_1.
\ee
By \eqref{eq:2.3} and \eqref{eq:2.4},
we have $\det(\bar{f}_{ij})=(\bar{f}_1)^p$, $\bar{f}_{1}>0$ and
$(\bar{f}_{ij})=(\tilde{f}_{ij})>0$. Thus $\bar{f}$ satisfies \eqref{eq:2.1}.

Since the composition of the two transformations fixes the
Calabi affine normal $Y=(0,\ldots,0,1)^T$, the two graphs
are Calabi affinely equivalent in the sense of
Definition~2.1 of \cite{XuLi2022}.
\unskip\nobreak\hfill $\Box$

Following Sections~2.2 and~2.3 of \cite{Xu2008} and
Section~2 of \cite{XZ}, we recall some basic formulas
in $\alpha$-relative geometry.
For $\alpha\in\bbr$, the $\alpha$-relative metric on $M$
is given by
\be\label{eq:2.5}
 G^{(\alpha)}:=\rho^\alpha\sum_{i,j=1}^n f_{ij}\,dx_i\,dx_j,
 \qquad
 \rho:=\bigl(\det(f_{ij})\bigr)^{-\frac1{n+2}}.
\ee
For $\alpha=1$, $G^{(1)}$ is the Blaschke metric.
For $\alpha=0$, we write $G:=G^{(0)}$ for the Calabi metric
\be\label{eq:2.6}
 G=\sum_{i,j=1}^n f_{ij}\,dx_i\,dx_j.
\ee
This is the relative metric with respect to the normalization
$Y=(0,\ldots,0,1)^T$; see \cite{Calabi,Pogorelov,LSZH,LXSJ}.
Let $U^{(\alpha)}$ be the $\alpha$-relative conormal
given by \eqref{eq:1.6}.
The corresponding relative normal $Y^{(\alpha)}$
is uniquely determined by
\be\label{eq:2.7}
 \langle U^{(\alpha)},Y^{(\alpha)}\rangle=1,\qquad
 \left\langle\tfrac{\partial U^{(\alpha)}}{\partial x_i},
              Y^{(\alpha)}\right\rangle=0,\quad i=1,\ldots,n.
\ee
The graph is an $\alpha$-relative parabolic affine hypersphere
when $Y^{(\alpha)}$ is constant.

We denote by $\nabla$, $\Delta$, $\langle\cdot,\cdot\rangle$,
and $|\cdot|$ the gradient, Laplace--Beltrami operator,
inner product, and norm with respect to the Calabi metric $G$,
respectively.
For $G^{(\alpha)}$, the corresponding symbols are $\nabla^{(\alpha)}$,
$\Delta^{(\alpha)}$, $\langle\cdot,\cdot\rangle_\alpha$, and
$|\cdot|_\alpha$.
For smooth functions $\varphi$ and $\psi$, the conformal relation
$G^{(\alpha)}=\rho^\alpha G$ gives
\begin{equation}\label{eq:2.8}
\begin{gathered}
 \Delta^{(\alpha)}\varphi
 =\rho^{-\alpha}\left(
   \Delta\varphi+\tfrac{(n-2)\alpha}{2}
   \langle\nabla\ln\rho,\nabla\varphi\rangle\right),\\
 \langle\nabla^{(\alpha)}\varphi,
        \nabla^{(\alpha)}\psi\rangle_\alpha
 =\rho^{-\alpha}
   \langle\nabla\varphi,\nabla\psi\rangle.
\end{gathered}
\end{equation}
Recall from \eqref{eq:1.8} that
\be\label{eq:2.9}
 \Phi^{(\alpha)}=\tfrac{|\nabla^{(\alpha)}\rho|_\alpha^2}{\rho^2}
 =|\nabla^{(\alpha)}\ln\rho|_\alpha^2.
\ee
In particular, we write $\Phi:=\Phi^{(0)}$, corresponding to the Calabi metric.

If $f$ satisfies \eqref{eq:1.7}, then
$\rho^{-\alpha}=a_{n+1}-a_i f_i$.
Differentiating this identity and using $G^{(\alpha)}=\rho^\alpha G$,
we obtain
\be\label{eq:2.10}
 \nabla^{(\alpha)}\ln\rho
 =\tfrac{a_i}{\alpha}\tfrac{\partial}{\partial x_i}.
\ee
Consequently, if $(a_1,\ldots,a_n)^T\ne0$, then
\eqref{eq:2.9} and \eqref{eq:2.10} give
\be\label{eq:2.11}
 \Phi^{(\alpha)}>0\qquad\text{on }\, \Omega.
\ee
The following lemma reformulates Proposition~3.1 of \cite{Xu2008}
as a differential inequality for $\ln\Phi^{(\alpha)}$.

\begin{lem}\label{lem:2.2}
Let $n\ge2$ and $\alpha\ne0$, and set $p:=\tfrac{n+2}{\alpha}$.
Let $f$ be a smooth strictly convex solution of \eqref{eq:1.7}
on $\Omega$ with $(a_1,\ldots,a_n)^T\ne0$. Then
\be\label{eq:2.12}
 \begin{aligned}
 \Delta^{(\alpha)}\ln\Phi^{(\alpha)}
 &\ge\tfrac1{n-1}|\nabla^{(\alpha)}\ln\Phi^{(\alpha)}|_\alpha^2+\tfrac{\alpha^2(p-n)(p-1)}{n-1}\Phi^{(\alpha)} \\
 &\quad+\alpha\left(
       \tfrac{2(p-n)}{n-1}+\tfrac{n+2-p}{2}\right)
       \langle\nabla^{(\alpha)}\ln\Phi^{(\alpha)},
              \nabla^{(\alpha)}\ln\rho\rangle_\alpha.
 \end{aligned}
\ee
\end{lem}

\textbf{Proof.}
The second identity in \eqref{eq:2.8} gives
\be\label{eq:2.13}
 \Phi=\tfrac{|\nabla\rho|^2}{\rho^2}
 =\rho^\alpha\Phi^{(\alpha)}.
\ee
By Proposition~3.1 of \cite{Xu2008}, we have
\be\label{eq:2.14}
 \Delta\Phi
 \ge \tfrac{n}{n-1}\tfrac{|\nabla\Phi|^2}{\Phi}
    -C_1\langle\nabla\Phi,\nabla\ln\rho\rangle+C_2\Phi^2,
\ee
where
$$
 C_1:=\tfrac{(n+2)(n-5)+8\alpha}{2(n-1)},\qquad
 C_2:=\tfrac{(n+2)^2-(n+2)(n+3)\alpha+2(n+1)\alpha^2}{n-1}.
$$
Moreover, Corollary~2.2 of \cite{Xu2008}
(see also (2.7) of \cite{XZ}) gives
$$
 \Delta\rho
 =\left(\alpha-\tfrac n2\right)\tfrac{|\nabla\rho|^2}{\rho}.
$$
It follows that
\be\label{eq:2.15}
 \Delta\ln\rho
 =\tfrac{\Delta\rho}{\rho}-\tfrac{|\nabla\rho|^2}{\rho^2}
 =\left(\alpha-\tfrac{n+2}{2}\right)\Phi.
\ee

Taking the logarithm of \eqref{eq:2.13} gives
\be\label{eq:2.16}
 \ln\Phi=\ln\Phi^{(\alpha)}+\alpha\ln\rho.
\ee
Dividing \eqref{eq:2.14} by $\Phi$ and using
$\Delta\ln\Phi=\Phi^{-1}\Delta\Phi-|\nabla\ln\Phi|^2$, we obtain
\be\label{eq:2.17}
 \Delta\ln\Phi
 \ge \tfrac1{n-1}|\nabla\ln\Phi|^2
     -C_1\langle\nabla\ln\Phi,\nabla\ln\rho\rangle+C_2\Phi.
\ee
Substituting \eqref{eq:2.16} into
\eqref{eq:2.17} and using
\eqref{eq:2.15}, we obtain
\be\label{eq:2.18}
 \begin{aligned}
 \Delta\ln\Phi^{(\alpha)}
 &\ge \tfrac1{n-1}|\nabla\ln\Phi^{(\alpha)}|^2
     +\left(\tfrac{2\alpha}{n-1}-C_1\right)
        \langle\nabla\ln\Phi^{(\alpha)},\nabla\ln\rho\rangle\\
 &\quad+\left[C_2-\alpha C_1
         +\alpha\left(\tfrac{n+2}{2}-\tfrac{(n-2)\alpha}{n-1}\right)
       \right]\Phi.
 \end{aligned}
\ee
By the first identity in \eqref{eq:2.8}, we have
\be\label{eq:2.19}
 \rho^\alpha\Delta^{(\alpha)}\ln\Phi^{(\alpha)}
 =\Delta\ln\Phi^{(\alpha)}
   +\tfrac{(n-2)\alpha}{2}
      \langle\nabla\ln\Phi^{(\alpha)},\nabla\ln\rho\rangle.
\ee
Substituting \eqref{eq:2.18} into
\eqref{eq:2.19} and using
\eqref{eq:2.13}, the second identity in \eqref{eq:2.8}, the
definitions of $C_1$ and $C_2$, and $\alpha p=n+2$, we obtain
\eqref{eq:2.12}.
\unskip\nobreak\hfill $\Box$

\section{The rigidity theorem}
\label{sec:3}

In this section, we first establish a global upper bound for
$\rho^{-\alpha}$ when $p>n$ by applying the weak maximum principle
for linear parabolic equations.
We then combine this bound with a section estimate for
$\Phi^{(\alpha)}$ to prove Theorem~\ref{thm:1.2}.

Let $f$ be a smooth strictly convex solution of \eqref{eq:2.1}
on $\bbr^n$ with $p>n$, and set $\gamma:=\tfrac{n}{p}\in(0,1)$.
Fix $x_0\in\bbr^n$ and let $e_1:=(1,0,\ldots,0)^T$.
Define
\be\label{eq:3.1}
 W(x,t):=f(x_0+x+te_1)-f(x_0)-Df(x_0)^Tx,\qquad t\ge0.
\ee
By convexity of $f$, we have
\be\label{eq:3.2}
 f(\zeta)\ge f(y)+Df(y)^T(\zeta-y),
 \qquad  y,\,\zeta\in\bbr^n.
\ee
Taking $y=x_0$ and $\zeta=x_0+x$ in \eqref{eq:3.2}
and using \eqref{eq:3.1}, we obtain
$$
 W(x,0)\ge0,\qquad W(0,0)=0.
$$
Differentiating \eqref{eq:3.1} gives
\be\label{eq:3.3}
 W_t(x,t)=f_1(x_0+x+te_1),\qquad
 W_{ij}(x,t)=f_{ij}(x_0+x+te_1).
\ee
It follows from \eqref{eq:2.1} and \eqref{eq:3.3} that the function $W$
satisfies the parabolic Monge--Amp\`ere equation
\be\label{eq:3.4}
 W_t=\bigl(\det(W_{ij})\bigr)^{\frac1p}.
\ee
Since $W_t>0$, $W(x,t)$ is increasing in $t$. Hence
\be\label{eq:3.5}
 W(x,t)\ge W(x,0), \qquad t\ge0.
\ee

For $c\ge1$, writing $x=\tfrac1c(cx)+(1-\tfrac1c)0$
and using the convexity of $W(\cdot,0)$, we obtain
$$
 W(x,0)\le\tfrac1cW(cx,0)
 +\left(1-\tfrac1c\right)W(0,0)
 =\tfrac1cW(cx,0).
$$
Thus
\be\label{eq:3.6}
 W(cx,0)\ge cW(x,0),\qquad x\in\bbr^n,\ c\ge1.
\ee
By strict convexity, $W(x,0)>0$ for $x\ne0$.
It follows from \eqref{eq:3.6} that
$$
 W(x,0)\ge |x|W\left(\tfrac{x}{|x|},0\right)
 \ge |x|\min_{|y|=1}W(y,0),\qquad |x|\ge1.
$$
Thus
\be\label{eq:3.7}
 W(x,0)\to+\infty\qquad\text{as }\;\;|x|\to+\infty.
\ee

We now apply the weak maximum principle to compare $W$
with its rescalings.

\begin{lem}\label{lem:3.1}
Let $f$ be a smooth strictly convex solution of \eqref{eq:2.1}
on $\bbr^n$ with $p>n$, and let $\gamma=\tfrac{n}{p}$.
For any $x_0\in\bbr^n$, let $W$ be defined by \eqref{eq:3.1}.
Then, for every $\lambda>1$ and $c>1$, we have
\be\label{eq:3.8}
 \lambda W\bigl(cx,\lambda^{\gamma-1}c^{2\gamma}t\bigr)
 \ge W(x,t),
 \qquad x\in\bbr^n,\ t\ge0.
\ee
\end{lem}

\textbf{Proof.}
Fix $\lambda,c>1$ and set
$$
 \mu:=\lambda^{\gamma-1}c^{2\gamma}>0,\qquad V(x,t):=\lambda W(cx,\mu t).
$$
We shall prove that $V(x,t)\ge W(x,t)$ for all
$x\in\bbr^n$ and $t\ge0$.
The chain rule gives
$$
 V_{ij}(x,t)=\lambda c^2 W_{ij}(cx,\mu t),\qquad
 V_t(x,t)=\lambda\mu W_t(cx,\mu t).
$$
Since $\lambda\mu=(\lambda c^2)^{\tfrac np}$, it follows from \eqref{eq:3.4} that
$$
 V_t(x,t)
 =\bigl(\det(V_{ij}(x,t))\bigr)^{\frac1p}.
$$
Thus $V$ and $W$ satisfy the same parabolic equation \eqref{eq:3.4}.

At $t=0$, it follows from \eqref{eq:3.6} and $W(x,0)\ge0$ that
\be\label{eq:3.9}
 V(x,0)=\lambda W(cx,0)\ge\lambda cW(x,0)\ge W(x,0).
\ee
Fix $T>0$. We next examine the behavior of $V-W$
at spatial infinity. For each $t\in[0,T]$, we have
\be\label{eq:3.10}
 x_0+x+te_1
 =\tfrac1c(x_0+cx+\mu te_1)
  +\left(1-\tfrac1c\right)(x_0+\eta(t)),
\ee
where $\eta(t):=\tfrac{(c-\mu)t}{c-1}e_1$. By the convexity of $f$ and \eqref{eq:3.10}, we obtain
\be\label{eq:3.11}
 f(x_0+x+te_1)
 \le \tfrac1c f(x_0+cx+\mu te_1)
    +\left(1-\tfrac1c\right)f(x_0+\eta(t)).
\ee
It follows from \eqref{eq:3.1} and \eqref{eq:3.11} that
\be\label{eq:3.12}
 W(x,t)\le\tfrac1c W(cx,\mu t)
 +\left(1-\tfrac1c\right)\bigl(f(x_0+\eta(t))-f(x_0)\bigr).
\ee
Since $t\mapsto f(x_0+\eta(t))$ is continuous on $[0,T]$, the constant
$$
 c_0:=\left(1-\tfrac1c\right)
   \max_{0\le t\le T}\abs{f(x_0+\eta(t))-f(x_0)}
$$
is finite and independent of $x$. By \eqref{eq:3.5} and \eqref{eq:3.12}, we obtain
$$
 V(x,t)-W(x,t)
 \ge \left(\lambda-\tfrac1c\right)W(cx,\mu t)-c_0
 \ge \left(\lambda-\tfrac1c\right)W(cx,0)-c_0.
$$
Since $\lambda-\tfrac1c>0$, it follows from \eqref{eq:3.7} that
$$
 V(x,t)-W(x,t)\to+\infty\qquad\text{as }\;\;\abs{x}\to+\infty
$$
uniformly for $t\in[0,T]$.

Let $B_R$ be the ball of radius $R$ centered at the origin. Hence, for sufficiently large $R$, we have
\be\label{eq:3.13}
 V\ge W\qquad\text{on }\;\;\partial B_R\times[0,T].
\ee
Set $u:=V-W$ and $P_s:=(1-s)(W_{ij})+s(V_{ij})$ for $0\le s\le1$.
Since $V$ and $W$ both satisfy \eqref{eq:3.4}, we have
$$
 u_t=\bigl(\det(V_{ij})\bigr)^{\frac1p}
     -\bigl(\det(W_{ij})\bigr)^{\frac1p}
     =\int_0^1\tfrac{d}{ds}(\det P_s)^{\frac1p}\,ds.
$$
Using $\tfrac{d}{ds}P_s=(u_{ij})$, we obtain
\be\label{eq:3.14}
 u_t-b^{ij}u_{ij}=0,\qquad
 b^{ij}:=\tfrac1p\int_0^1
 (\det P_s)^{\frac1p}(P_s^{-1})^{ij}\,ds.
\ee
Here, $P_s^{-1}$ denotes the inverse matrix of $P_s$.
Since $P_s$ is continuous and positive definite on
$\overline{B_R}\times[0,T]\times[0,1]$, the coefficient matrix
$(b^{ij})$ is continuous and positive definite on
$\overline{B_R}\times[0,T]$. By compactness, its smallest eigenvalue
has a positive lower bound and its largest eigenvalue has a finite
upper bound. Thus \eqref{eq:3.14} is uniformly
parabolic.
By \eqref{eq:3.9} and \eqref{eq:3.13}, $u\ge0$ on the parabolic boundary
$$
 \bigl(\overline{B_R}\times\{0\}\bigr)
 \cup\bigl(\partial B_R\times[0,T]\bigr).
$$
Applying the weak maximum principle stated as Theorem~8(ii)
in Section~7.1.4 of \cite{Evans}, we have $V\ge W$ on
$B_R\times[0,T]$. Letting $R\to+\infty$, we obtain $V\ge W$ on
$\bbr^n\times[0,T]$. Since $T>0$ is arbitrary, \eqref{eq:3.8} follows.
\unskip\nobreak\hfill $\Box$

We next use \eqref{eq:3.8} to obtain a global upper bound for $\rho^{-\alpha}$.

\begin{lem}\label{lem:3.2}
Let $f$ be a smooth strictly convex solution of \eqref{eq:2.1}
on $\bbr^n$ with $p>n$. Then there exists a constant $Q>0$
such that
\be\label{eq:3.15}
 0<\rho^{-\alpha}\le Q\qquad\text{on }\bbr^n.
\ee
\end{lem}

\textbf{Proof.}
Letting $c\to1^+$ in \eqref{eq:3.8} and using
the continuity of $W$, we obtain
\be\label{eq:3.16}
 \lambda W(x,\lambda^{\gamma-1}t)\ge W(x,t),
 \qquad \lambda>1,\ t\ge0,\ x\in\bbr^n.
\ee
By \eqref{eq:3.16}, we have
\be\label{eq:3.17}
 W(x,t)+(\gamma-1)tW_t(x,t)=\lim_{\lambda\to1^+}
 \tfrac{\lambda W(x,\lambda^{\gamma-1}t)-W(x,t)}
       {\lambda-1}\ge0.
\ee
Fix $\bar x\in\bbr^n$. For any $T>0$, choose the base point
$x_0=\bar x-Te_1$. Then from \eqref{eq:3.1} and \eqref{eq:3.3}, we get
$$
 W(0,T)=f(\bar x)-f(\bar x-Te_1),\qquad W_t(0,T)=f_1(\bar x).
$$
Applying \eqref{eq:3.17} at $(0,T)$ gives
$$
 (1-\gamma)Tf_1(\bar x)\le f(\bar x)-f(\bar x-Te_1).
$$
Taking $y=0$ and $\zeta=\bar x-Te_1$ in \eqref{eq:3.2}, we obtain
$$
 f(\bar x-Te_1)\ge f(0)+Df(0)^T\bar x-Tf_1(0).
$$
Combining the two inequalities and dividing by $T$, we obtain
$$
 (1-\gamma)f_1(\bar x)
 \le f_1(0)+\tfrac{f(\bar x)-f(0)-Df(0)^T\bar x}{T}.
$$
Letting $T\to+\infty$ and using $\gamma=\tfrac np<1$, we obtain
$$
 0<f_1(\bar x)\le Q,\qquad Q:=\tfrac{f_1(0)}{1-\gamma}.
$$
Since $\bar x\in\bbr^n$ is arbitrary and $\rho^{-\alpha}=f_1$
by \eqref{eq:2.1} and \eqref{eq:2.5}, this proves \eqref{eq:3.15}.
\unskip\nobreak\hfill $\Box$

Using Lemma~\ref{lem:2.2}, we now derive the following
estimate for $\Phi^{(\alpha)}$ on sections.

\begin{lem}\label{lem:3.3}
Let $f$ be a smooth strictly convex solution of \eqref{eq:2.1}
on a convex domain $\Omega\subset\bbr^n$, $n\ge2$, with $p>n$.
For $x_0\in\Omega$ and $C>0$, set
\be\label{eq:3.18}
 \widehat f(x):=f(x)-f(x_0)-Df(x_0)^T(x-x_0),\quad
 M_C:=\{x\in\Omega:\widehat f(x)\le C\}.
\ee
If $M_C$ is compactly contained in $\Omega$, then
\be\label{eq:3.19}
 \Phi^{(\alpha)}(x_0)\le\tfrac{\kappa(n,p)}{C}\max_{M_C}\rho^{-\alpha},
\ee
where $\kappa(n,p)>0$ depends only on $n$ and $p$.
\end{lem}

\textbf{Proof.}
By \eqref{eq:3.18} and convexity of $f$, we have
$$
 \widehat f(x_0)=0,\qquad \widehat f\ge0\quad\text{on }\Omega.
$$
It follows from \eqref{eq:2.1} and \eqref{eq:2.5} that
$\rho^{-\alpha}=f_1$.
Taking $\mathbf{a}=(-1,0,\ldots,0)^T$  in \eqref{eq:2.10}
and using \eqref{eq:2.11}, we obtain
\be\label{eq:3.20}
 \nabla^{(\alpha)}\ln\rho
 =-\tfrac1\alpha\tfrac{\partial}{\partial x_1},\qquad
 \Phi^{(\alpha)}>0.
\ee
From \eqref{eq:3.18}, we have $\widehat f_1=f_1-f_1(x_0)$ and
$\widehat f_{ij}=f_{ij}$. Differentiating the determinant equation in
\eqref{eq:2.1} and using the conformal change formula \eqref{eq:2.8},
we obtain
$$
 \Delta\widehat f=n-\tfrac{p}{2f_1}\widehat f_1,\qquad
 \Delta^{(\alpha)}\widehat f
 =nf_1-\tfrac{p+n-2}{2}\widehat f_1.
$$
Hence, by \eqref{eq:3.20}, we obtain
\begin{equation}\label{eq:3.21}
\begin{gathered}
 \langle\nabla^{(\alpha)}\widehat f,
        \nabla^{(\alpha)}\ln\rho\rangle_\alpha
 =-\tfrac{f_1-f_1(x_0)}{\alpha},\\
 \Delta^{(\alpha)}\widehat f
 =nf_1-\tfrac{p+n-2}{2}\bigl(f_1-f_1(x_0)\bigr).
\end{gathered}
\end{equation}
Define
\be\label{eq:3.22}
 F:=(C-\widehat f)^{n-1}\Phi^{(\alpha)}\ge0\qquad\text{on }\;\;M_C.
\ee
Then we have
$$
 F=0\quad\text{on }\;\;\partial M_C,\qquad
 F(x_0)=C^{n-1}\Phi^{(\alpha)}(x_0)>0.
$$
Since $M_C$ is compact, $F$ attains a maximum
at an interior point $x^*$ of $M_C$ with $F(x^*)>0$.
Then at $x^*$, we have
\be\label{eq:3.23}
 \nabla^{(\alpha)}\ln\Phi^{(\alpha)}
 =\tfrac{n-1}{C-\widehat f}\nabla^{(\alpha)}\widehat f,\qquad
 \Delta^{(\alpha)}\ln F\le0.
\ee
It follows from \eqref{eq:3.22} that
\begin{equation}\label{eq:3.24}
\begin{aligned}
\Delta^{(\alpha)}\ln F
&=\Delta^{(\alpha)}\ln\Phi^{(\alpha)}
 +(n-1)\Delta^{(\alpha)}\ln(C-\widehat f)\\
&=\Delta^{(\alpha)}\ln\Phi^{(\alpha)}
 -\tfrac{(n-1)\Delta^{(\alpha)}\widehat f}{C-\widehat f}
 -\tfrac{(n-1)|\nabla^{(\alpha)}\widehat f|_\alpha^2}{(C-\widehat f)^2}.
\end{aligned}
\end{equation}
Substituting \eqref{eq:2.12} into \eqref{eq:3.24} and using \eqref{eq:3.21} and \eqref{eq:3.23}, we obtain at $x^*$
\be\label{eq:3.25}
 \begin{aligned}
 0\ge\Delta^{(\alpha)}\ln F
 &\ge\tfrac{\alpha^2(p-n)(p-1)}{n-1}\Phi^{(\alpha)}
      -\tfrac{n(n-1)f_1}{C-\widehat f}\\
 &\quad+\tfrac{(n-1)(p-2)-2(p-n)}{C-\widehat f}
           \bigl(f_1-f_1(x_0)\bigr).
 \end{aligned}
\ee
Since $f_1>0$ and $x_0,x^*\in M_C$, we have
\be\label{eq:3.26}
 |f_1(x^*)-f_1(x_0)|\le\max_{M_C}f_1.
\ee
Since $p>n$ and $\alpha=\tfrac{n+2}{p}$, it follows from
\eqref{eq:3.25} and \eqref{eq:3.26} that
\be\label{eq:3.27}
 \Phi^{(\alpha)}(x^*)\le
 \tfrac{\kappa(n,p)}{C-\widehat f(x^*)}\max_{M_C}f_1,
\ee
where $\kappa(n,p)>0$ depends only on $n$ and $p$.
Since $\widehat f(x_0)=0$, $\widehat f(x^*)\ge0$, and
$F(x_0)\le F(x^*)$, it follows from \eqref{eq:3.27} that
$$
 \begin{aligned}
 C^{n-1}\Phi^{(\alpha)}(x_0)
 &\le (C-\widehat f(x^*))^{n-1}\Phi^{(\alpha)}(x^*)\le \kappa(n,p)(C-\widehat f(x^*))^{n-2}\max_{M_C}f_1\\
 &\le \kappa(n,p)C^{n-2}\max_{M_C}f_1.
 \end{aligned}
$$
Dividing by $C^{n-1}$ and using $f_1=\rho^{-\alpha}$,
we obtain \eqref{eq:3.19}.
\unskip\nobreak\hfill $\Box$

\medskip
\textbf{Proof of Theorem~\ref{thm:1.2}.}
We first consider the case $0<\alpha<\tfrac{n+2}{n}$,
for which $p=\tfrac{n+2}{\alpha}>n$.
Assume that $(a_1,\ldots,a_n)^T\ne0$. By Lemma~\ref{lem:2.1},
the normalized solution, again denoted by $f$, satisfies
\eqref{eq:2.1} on $\bbr^n$. By Lemma~\ref{lem:3.2}, there exists a constant $Q>0$
such that $\rho^{-\alpha}\le Q$ on $\bbr^n$.

Fix $x_0\in\bbr^n$ and define $\widehat f$ and $M_C$ by \eqref{eq:3.18}
with $\Omega=\bbr^n$.
It follows from \eqref{eq:3.1} and \eqref{eq:3.7} that
$$
 \widehat f(x)=W(x-x_0,0)\to+\infty
 \qquad\text{as }\abs{x}\to+\infty.
$$
Thus $M_C$ is compact for every $C>0$.
By \eqref{eq:2.11}, Lemma~\ref{lem:3.3} and
$\max_{M_C}\rho^{-\alpha}\le Q$, we obtain
\be\label{eq:3.28}
 0<\Phi^{(\alpha)}(x_0)\le\tfrac{\kappa(n,p)Q}{C}
 \qquad\text{for every }C>0.
\ee
Letting $C\to+\infty$ in \eqref{eq:3.28} forces $\Phi^{(\alpha)}(x_0)=0$,
which is a contradiction. Hence $(a_1,\ldots,a_n)^T=0$.
The original equation \eqref{eq:1.7} now reduces to
$$
 \det(f_{ij})=a_{n+1}^{p}>0.
$$
By the J\"{o}rgens--Calabi--Pogorelov theorem
\cite{Calabi,Jorgens,Pogorelov}, we conclude that $f$ is a
quadratic polynomial.
The remaining cases $\alpha<0$ and
$\alpha>n+2$ follow from Theorem~\ref{thm:1.1}.
This completes the proof of Theorem~\ref{thm:1.2}.
\unskip\nobreak\hfill $\Box$

\section{Construction of non-quadratic solutions}
\label{sec:4}

In this section, we construct non-quadratic solutions to show
that the rigidity ranges in Theorem~\ref{thm:1.2} and
Theorem~\ref{thm:1.4} are sharp for entire graphs and
Euclidean complete graphs, respectively.

\textbf{Proof of Theorem~\ref{thm:1.3}.}
We first verify that the function $f_\alpha$ defined in \eqref{eq:1.10} is a
non-quadratic entire solution of \eqref{eq:1.7} for
$\mathbf{a}=(-1,0,\ldots,0,1)^T$.
Recall that $p=\tfrac{n+2}{\alpha}\in[1,n]$ and
$k\in\{1,\ldots,n-1\}$ satisfies $k\le p\le k+1$.
By the definition of $H_p$ in \eqref{eq:1.11}, we have
\be\label{eq:4.1}
 H_p'(r)=r^{k-1-p}\bigl[(k+1-p)+(p-k)r\bigr]>0.
\ee
Since $0\le p-k\le1$, the function $r\mapsto r^{p-k}$ is
concave on $(0,+\infty)$. Using its tangent line at $r=1$, we obtain
$$
r^{p-k}\le 1+(p-k)(r-1)=(k+1-p)+(p-k)r
$$
for all $r>0$. It follows from \eqref{eq:4.1} that
$H_p'(r)\ge\tfrac1r$.
Integrating this inequality and using $H_p(1)=0$, we obtain
\be\label{eq:4.2}
 \lim_{r\to0^+}H_p(r)=-\infty,\qquad
 \lim_{r\to+\infty}H_p(r)=+\infty.
\ee
It follows from \eqref{eq:4.1} and \eqref{eq:4.2} that
$H_p$ is an increasing diffeomorphism from $(0,+\infty)$
onto $\bbr$.

With $\sigma$ as in \eqref{eq:1.11}, set
$z:=H_p^{-1}(\sigma)>0$.
Since $H_p^{-1}$ is smooth on $\bbr$, \eqref{eq:1.10} defines
a smooth function $f_\alpha$ on $\bbr^n$.
Differentiating $H_p(z)=\sigma$ with respect to $\sigma$
and using \eqref{eq:4.1}, we obtain
\be\label{eq:4.3}
 z'(\sigma)=\tfrac{1}{H_p'(z(\sigma))}
           =\tfrac{z(\sigma)^{p-k+1}}{
          (k+1-p)+(p-k)z(\sigma)}>0.
\ee
Differentiating \eqref{eq:1.10} with respect to $x_1$, we obtain
\be\label{eq:4.4}
1+(f_\alpha)_1=z>0.
\ee
Write $y:=(x_2,\ldots,x_k)^T$ and $w:=(p-k)x_{k+1}$.
The Hessian $D_x^2f_\alpha$
is given by
\be\label{eq:4.5}
\setlength{\arraycolsep}{4pt}
D_x^2f_\alpha=
\begin{pmatrix}
z' & z'y^T & z'w & 0\\
z'y & zI_{k-1}+z'yy^T & z'wy & 0\\
z'w & z'wy^T & (k+1-p)+(p-k)z+z'w^2 & 0\\
0 & 0 & 0 & I_{n-k-1}
\end{pmatrix},
\ee
where blocks of size zero are omitted.
For $s,t\in\bbr$, $v\in\bbr^{k-1}$, and $\eta\in\bbr^{n-k-1}$,
set $\xi:=(s,v^T,t,\eta^T)^T$. By \eqref{eq:4.5}, we have
$$
 \xi^T D_x^2f_\alpha\,\xi
 = z'(s+y^Tv+wt)^2
   +z|v|^2+\bigl[(k+1-p)+(p-k)z\bigr]t^2+|\eta|^2.
$$
Since $z,z'>0$ and $k\le p\le k+1$, we have
$\xi^T D_x^2f_\alpha\,\xi>0$ for every $\xi\ne0$, which shows
that $D_x^2f_\alpha$ is positive definite.
Taking the determinant in \eqref{eq:4.5} and using
\eqref{eq:4.3} and \eqref{eq:4.4}, we obtain
\be\label{eq:4.6}
 \det D_x^2f_\alpha=z'\,z^{k-1}\bigl[(k+1-p)+(p-k)z\bigr]=z^p
 =\bigl(1+(f_\alpha)_1\bigr)^p.
\ee
Thus $f_\alpha$ is a smooth strictly convex non-quadratic entire
solution of \eqref{eq:1.7} for
$\mathbf{a}=(-1,0,\ldots,0,1)^T$.

By \eqref{eq:4.6}, $f_\alpha+x_1$
satisfies \eqref{eq:2.1}. Reversing the normalization in
Lemma~\ref{lem:2.1}, we obtain a smooth strictly convex
non-quadratic entire solution of \eqref{eq:1.7} for every
$\mathbf{a}$ with $(a_1,\ldots,a_n)^T\ne0$.
This completes the proof of Theorem~\ref{thm:1.3}.
\unskip\nobreak\hfill $\Box$

\medskip
\textbf{Proof of Theorem~\ref{thm:1.4}.}
\emph{(i) Rigidity.} Let $f$ be a smooth strictly convex solution of \eqref{eq:1.7}
on a convex domain $\Omega\subset\bbr^n$ whose graph is
Euclidean complete.
Fix $x_0\in\Omega$ and subtract the tangent plane at $x_0$,
writing $\widehat{f}(x):=f(x)-f(x_0)-Df(x_0)\cdot(x-x_0)$.
Then $\widehat{f}(x_0)=0$ and $\widehat{f}>0$ away from $x_0$.
Choose $r>0$ with $\overline{B_r(x_0)}\subset\Omega$ and set
$c=\min_{\partial B_r(x_0)}\widehat{f}>0$. Convexity along rays gives
$\widehat{f}(x)\ge c|x-x_0|/r$ whenever $|x-x_0|\ge r$.
Consequently every finite sublevel set (i.e.\emph{section}) of $\widehat{f}$ is bounded.
If a sequence in such a sublevel set converged to a finite boundary
point $b\in\partial\Omega$, convexity and continuity along the
segments from $x_0$ to the sequence would imply that
$\widehat{f}(x_0+t(b-x_0))$ is bounded for $0\le t<1$.
This convex function of $t$ has finite total variation on $[0,1)$.
The corresponding curve in the graph of $f$ therefore has finite
Euclidean length, but has no endpoint in the graph, contradicting
completeness. Hence every section is compactly contained in $\Omega$.
Thus the arguments in Sections~3 and~4 of Xu and Zhu \cite{XZ}
remain valid and yield $\Phi\equiv0$ whenever
$\alpha\notin[\tfrac{n+2}{n+1},n+2]$.
It then follows from Theorems~3.27 and~3.45 of \cite{LSZH} that $f$ is a quadratic polynomial. 

\emph{(ii) Sharpness.} Let
$\alpha\in[\tfrac{n+2}{n+1},n+2]$ and set
$p:=\tfrac{n+2}{\alpha}\in[1,n+1]$.
Since every entire graph is Euclidean complete,
it follows from Theorem~\ref{thm:1.3} that it suffices
to consider the case $n<p\le n+1$.
We verify that the function $f_\alpha$ defined in
\eqref{eq:1.14} is a smooth strictly convex non-quadratic solution of
\eqref{eq:1.7} for $\mathbf{a}=(-1,0,\ldots,0,1)^T$
and that its graph is Euclidean complete.
Recall from \eqref{eq:1.13} that
\be\label{eq:4.7}
 \sigma(x)=x_1+\tfrac12\sum_{i=2}^n x_i^2,\qquad
 \Omega=\{x\in\bbr^n:\sigma(x)<\tfrac1{p-n}\}.
\ee
Set
\be\label{eq:4.8}
 H_p(r):=\int_1^r t^{n-1-p}\,dt
 =\tfrac{1-r^{-(p-n)}}{p-n},\qquad r>0.
\ee
Then $H_p$ is an increasing diffeomorphism from
$(0,+\infty)$ onto $(-\infty,\tfrac1{p-n})$.
For $x\in\Omega$, set
\be\label{eq:4.9}
 z:=H_p^{-1}(\sigma(x))
 =\bigl(1-(p-n)\sigma(x)\bigr)^{-\frac1{p-n}}.
\ee
The function $f_\alpha$ in \eqref{eq:1.14} can be written as
\be\label{eq:4.10}
 \begin{aligned}
 f_\alpha(x)
 &=\int_0^{\sigma(x)}H_p^{-1}(s)\,ds-x_1+1\\
 &=-x_1+1+
 \begin{cases}
 \tfrac{\bigl(1-(p-n)\sigma(x)\bigr)^{-\frac{n+1-p}{p-n}}-1}{n+1-p},
 & n<p<n+1,\\[6pt]
 -\ln\bigl(1-\sigma(x)\bigr), & p=n+1.
 \end{cases}
 \end{aligned}
\ee
Differentiating \eqref{eq:4.10}, we obtain
$$
 1+(f_\alpha)_1=\bigl(1-(p-n)\sigma(x)\bigr)^{-\frac1{p-n}}>0.
$$
Similar to the proof of Theorem~\ref{thm:1.3}, we have
\be\label{eq:4.11}
 D_x^2f_\alpha>0,\qquad
 \det D_x^2f_\alpha
 =\bigl(1-(p-n)\sigma(x)\bigr)^{-\frac p{p-n}}
 =\bigl(1+(f_\alpha)_1\bigr)^p.
\ee
It follows that $f_\alpha$ is a smooth strictly convex non-quadratic
solution of \eqref{eq:1.7} for
$\mathbf{a}=(-1,0,\ldots,0,1)^T$.
By \eqref{eq:4.7}, as $x$ approaches any point of
$\partial\Omega$, we have $\sigma(x)\to\tfrac1{p-n}$
from below.
It follows from \eqref{eq:4.10} that $f_\alpha(x)\to+\infty$.
Therefore the graph of $f_\alpha$  is Euclidean complete.

Since $f_\alpha+x_1$ satisfies \eqref{eq:2.1}, reversing
the normalization in Lemma~\ref{lem:2.1}, we obtain a smooth
strictly convex non-quadratic solution of \eqref{eq:1.7}
with a Euclidean complete graph for every $\mathbf{a}$ with
$(a_1,\ldots,a_n)^T\ne0$.  This completes the proof of Theorem~\ref{thm:1.4}.
\unskip\nobreak\hfill $\Box$

\begin{rmk}\label{rmk:4.1}
The two critical values $p=n$ and $p=n+1$ arise naturally
from the above construction.
Extending the integral formulas in \eqref{eq:4.8} and
\eqref{eq:4.10} to all $p\ge n$, we obtain, for $z>0$,
$$
 \sigma(x)=H_p(z)=\int_1^z t^{n-1-p}\,dt,\qquad
 f_\alpha(x)+x_1-1=\int_1^z t^{n-p}\,dt,
$$
where the latter identity follows from the change of
variables $s=H_p(t)$.
The first integral determines the domain of $f_\alpha$,
while the second determines its boundary behavior.
As $z\to+\infty$, the first integral diverges if and
only if $p=n$, whereas the second diverges if and only
if $p\le n+1$.
Combining this with the construction in \eqref{eq:1.10},
we see that $f_\alpha$ is entire for $1\le p\le n$,
whereas for $n<p\le n+1$, $f_\alpha$ is not entire
but its graph is Euclidean complete.
\end{rmk}

\vskip3mm
\paragraph*{\textbf{Funding}}
This work was supported by the National Natural Science Foundation of China (Grant No.~12501063), the NSF of Henan Province (Grant No.~262300421852, No.~252300421303).

\end{document}